\documentclass[11pt,a4paper]{article}
\usepackage[margin=1in]{geometry}
\usepackage[T1]{fontenc}
\usepackage[utf8]{inputenc}
\usepackage{lmodern,amsmath,amssymb,amsthm}
\usepackage[hidelinks]{hyperref}
\usepackage{microtype}

\newtheorem{mainthm}{Theorem}

\newtheorem{lem}{Lemma}[section]
\newtheorem{prop}[lem]{Proposition}
\newtheorem{cor}[lem]{Corollary}
\theoremstyle{definition}
\newtheorem{example}[lem]{Example}
\newtheorem{rem}[lem]{Remark}
\newcommand{\genbrace}[1]{\langle #1\rangle_{\mathrm{sb}}}
\newcommand{\Soc}{\operatorname{Soc}}
\newcommand{\Aut}{\operatorname{Aut}}
\newcommand{\U}{(\mathcal U)}
\title{On the sub-skew brace lattice of a skew brace}
\author{Maria Ferrara\thanks{Dipartimento di Scienze, Tecnologia, Ingegneria e Matematica,  Universit\`a Pegaso,  Centro Direzionale Isola F2 - Napoli,  Italy.  E-mail: \texttt{maria.ferrara1@unipegaso.it}.}
\and Vicent P\'erez-Calabuig\thanks{Departament de Matem\`atiques, Universitat de Val\`encia, Av. Vicent Andr\'es Estell\'es, 19, 46100 Burjassot, Val\`encia, Spain. E-mail: \texttt{vicent.perez-calabuig@uv.es}.}
\and Marco Trombetti\thanks{Dipartimento di Matematica e Applicazioni ``Renato Caccioppoli'', Universit\`a degli Studi di Napoli Federico II, Complesso Universitario Monte S. Angelo, Via Cintia, 80126 Napoli, Italy. E-mail: \texttt{marco.trombetti@unina.it}.}}
\date{}
\begin{document}
\maketitle
\begin{abstract}
We investigate the extent to which the structure of a skew brace is determined by the lattice of its sub-skew braces. We show that a finite skew brace has a distributive sub-skew brace lattice if and only if it has exactly one sub-skew brace of each divisor order, thereby obtaining an analogue of Ore's theorem (such skew braces turn out to be supersoluble). Within the class of finite weakly soluble skew braces, the same property is equivalent to hereditary one-generation and to uniqueness at prime-power orders (the weak solubility assumption cannot be omitted from either criterion). We also show that every sub-skew brace of an infinite supersoluble skew brace $B$ is one-generated if and only if $(B,+)\simeq(\mathbb Z,+)$. Finally, for the structure skew brace of a finite non-degenerate set-theoretic solution of the Yang--Baxter equation, we characterize distributivity, hereditary one-generation and uniqueness of finite-index sub-skew braces directly in terms of the solution. These conditions hold precisely when the subsolution lattice of the derived solution has two elements, or, equivalently, when the diagonal permutation of the derived solution is transitive, or when the solution is a permutation solution whose two defining permutations have transitive product. More generally, if the derived subsolution lattice is distributive, the additive structure group is free abelian of rank equal to the number of its atoms. In all cases where the structure skew brace lattice is not distributive, a finite quotient of the structure skew brace contains a trivial elementary abelian sub-skew brace of order $p^2$ for some prime $p$.
\end{abstract}

\section{Introduction}

One of the classical problems of group theory is to determine the extent to which the structure of a group is reflected in the orders and the mutual positions of its subgroups. At one extreme, finite cyclic groups are characterized by the existence of exactly one subgroup of each possible order (in fact, a slightly stronger statement holds: a finite group $G$ is cyclic as soon as it has {\it at most} one cyclic subgroup of each order). 
Thus, in the group-theoretic setting, the existence of subgroups of all possible divisor orders follows from the uniqueness assumption alone. A deeper result, due to Ore \cite{Ore}, asserts that the lattice of subgroups of a group is distributive if and only if the group is locally cyclic. Consequently, for finite groups the uniqueness of subgroups of prescribed order, the cyclicity of every subgroup and the distributivity of the subgroup lattice are all equivalent.

The purpose of this paper is to investigate the extent to which this classical rigidity phenomenon survives in the theory of skew braces. The notion of a brace was introduced by~Rump~\cite{Rump} in 2007, in connection with radical rings and involutive set-theoretic solutions of the Yang--Baxter equation. In 2017, Guarnieri and Vendramin \cite{GV} removed the commutativity assumption on the additive group, introducing skew braces as a framework for non-degenerate solutions that need not be involutive. A skew brace $B$ carries two group structures, $(B,+)$ and~$(B,\circ)$, related by a compatibility law. Its sub-skew braces are precisely those subsets that are subgroups with respect to both operations. In particular, uniqueness of sub-skew braces of a given order is a condition on the interaction between the two group structures rather than on either group in isolation.

There are two fundamental difficulties in extending the group-theoretic argument to skew braces. First, an element may generate a skew brace without generating either of its underlying groups, so there is no a priori formula for the number of generators of a one-generated skew brace. Secondly, uniqueness of a sub-skew brace of a given order does not in general imply its normality in either underlying group. Even the existence of a sub-skew brace of every divisor order is not guaranteed by the existence of subgroups of those orders in both underlying groups.

The difference from the case of groups is already apparent in order $p^2$, for an odd prime~$p$. Consider the brace associated with the nilpotent ring $R=\mathbb F_p t\oplus\mathbb F_p t^2$, with $t^3=0$, via the operation $x\circ y=x+y+xy$. Its only non-zero proper sub-skew brace is $\mathbb F_p t^2$, so its sub-skew brace lattice is isomorphic to the subgroup lattice of the cyclic group $C_{p^2}$. Yet both $(R,+)$ and~$(R,\circ)$ are isomorphic to $C_p\times C_p$. Thus even a sub-skew brace lattice indistinguishable from that of a finite cyclic group need not force cyclicity of either group. We give further examples in~Section~\ref{sec:examples}, including one in which both underlying groups are non-abelian and the skew brace is not even centrally nilpotent-by-centrally nilpotent. Note however that $0<\mathbb F_p t^2<R$ is a series of ideals with factors of order $p$. Thus the following question seems natural: Is every finite skew brace with a distributive sub-skew brace lattice supersoluble? Another natural question is how distributivity is related to the uniqueness of sub-skew braces of prescribed order and to the condition that every sub-skew brace is one-generated.

These questions fit into the recent development of the structure theory of skew braces. Finite skew braces of square-free order, studied in \cite{AlabdaliByott21}, are supersoluble, and finite supersoluble skew braces admit Sylow towers \cite{SS}. Recent work on Dedekind skew braces \cite{CDDFFT} addresses a related question, namely how assumptions on the ideal structure of sub-skew braces constrain the whole skew brace. On the other hand, the existence theorems of Sylow and Hall type \cite{BPP,Sylow,Truman}, together with the Schur--Zassenhaus theorem \cite{Damele,FT}, provide a setting in which questions about uniqueness, rather than merely existence, of sub-skew braces of prescribed order can be investigated systematically. In the infinite setting, the theory of almost polycyclic skew braces \cite{AP,SS} makes it possible to approach the corresponding questions through finite quotients and ideals of finite index.

We say that a finite skew brace $B$ has property $\U$ if, for every positive divisor $d$ of $|B|$, there is exactly one sub-skew brace $B_d$ of $B$ of order $d$. Write $\mathcal L(B)$ for the lattice of sub-skew braces of $B$ and $\mathcal D(n)$ for the lattice of positive divisors of $n$, ordered by divisibility. Our first theorem shows that, although property $\U$ does not determine either underlying group, it forces supersolubility. Moreover, the entire sub-skew brace lattice and the arithmetic of generation turn out to be exactly those of a finite cyclic group of the same order.

\begin{mainthm}\label{thm:A}
Let $B$ be a finite skew brace with property $\U$. Then $B$ is supersoluble and the map $d\mapsto B_d$ is a lattice isomorphism $\mathcal D(|B|)\simeq\mathcal L(B)$. Moreover, for all divisors $d,e$ of $|B|$,
$$B_d\cap B_e=B_{\gcd(d,e)},\qquad B_d+B_e=B_d\circ B_e=B_{\operatorname{lcm}(d,e)},$$
and the sub-skew brace $B_d$ has precisely $\varphi(d)$ generators as a skew brace, where $\varphi$ denotes Euler's totient function.
\end{mainthm}

In particular, if $B$ has property $\U$, then $\mathcal L(B)$ is distributive. Our next theorem shows that the converse also holds.

\begin{mainthm}\label{thm:B}
The following conditions on a finite skew brace $B$ are equivalent:
\begin{enumerate}
\item the skew brace $B$ has property $\U$;
\item the skew brace $B$ is weakly soluble and every sub-skew brace of $B$ is one-generated;
\item the lattice $\mathcal L(B)$ is distributive;
\item the skew brace $B$ is weakly soluble and, for every prime $p$ and every positive integer $k$, $B$ has at most one sub-skew brace of order $p^k$;
\item the lattices $\mathcal L(B)$ and $\mathcal D(|B|)$ are isomorphic.
\end{enumerate}
If these conditions hold, then $B$ is supersoluble.
\end{mainthm}

The weak solubility assumptions in (2) and (4) cannot be omitted, even if the remaining requirements in (2) and (4) are imposed simultaneously (see the example of a simple skew brace of order $12$ in Section~\ref{sec:examples}).

\smallskip

We now consider infinite supersoluble skew braces. A finitely generated locally cyclic group is cyclic, and hence is isomorphic to $\mathbb Z$ if it is infinite. We ask what can be said about an infinite supersoluble skew brace all of whose sub-skew braces are one-generated. We denote the socle of a skew brace $B$ by $\Soc(B)$.

\begin{mainthm}\label{thm:C}
Let $B$ be an infinite supersoluble skew brace. Then every sub-skew brace of $B$ is one-generated if and only if $(B,+)\simeq(\mathbb Z,+)$.
\end{mainthm}

There are precisely two isomorphism classes of skew braces with infinite cyclic additive group (see \cite[Section 2]{CDDFFT} and \cite[proof of Proposition 6]{RumpCyclic}): the trivial skew brace and the skew brace on $\mathbb Z$ with $a\circ b=a+(-1)^a b$. Both are supersoluble.

Finally, we consider the structure skew brace $G(X,r)$ of a non-empty finite non-degenerate solution $(X,r)$ of the Yang--Baxter equation. Although $G(X,r)$ is infinite, it need not be supersoluble. We characterize the solutions for which $\mathcal L(G(X,r))$ is distributive, or equivalently every sub-skew brace of $G(X,r)$ is one-generated. For a solution $(Y,s)$, let $\mathcal S(Y,s)$ denote the lattice of its subsolutions, including the empty subsolution. We write $(X,r_{\mathrm{der}})$ for the derived solution of $(X,r)$. See Section~\ref{sec:YBE} for the definitions of $G(X,r)$ and $r_{\mathrm{der}}$.

\begin{mainthm}\label{thm:D}
Let $(X,r)$ be a non-empty finite bijective non-degenerate set-theoretic solution of the Yang--Baxter equation and let $G=G(X,r)$. The following conditions are equivalent:
\begin{enumerate}
\item every sub-skew brace of $G$ is one-generated;
\item every finite-index sub-skew brace of $G$ is one-generated;
\item the lattice $\mathcal L(G)$ is distributive;
\item for every positive integer $n$, there is at most one sub-skew brace of $G$ of index $n$;
\item every finite homomorphic image of $G$ has property $\U$;
\item the group $(G,\circ)$ is infinite cyclic;
\item the skew brace $G$ is the trivial skew brace on the infinite cyclic group;
\item there are commuting permutations $f,g$ of $X$ such that $r(x,y)=(f(y),g(x))$ for all $x,y\in X$ and $fg$ acts transitively on $X$;
\item the derived solution of $(X,r)$ is indecomposable and $(G,\circ)$ is torsion-free;
\item the lattice $\mathcal S(X,r_{\mathrm{der}})$ is distributive and the derived solution is indecomposable;
\item the lattice $\mathcal S(X,r_{\mathrm{der}})$ has exactly two elements (equivalently, it has a unique atom);
\item the diagonal permutation $d$ of the derived solution, defined by $d(x)=\theta_x(x)$, is transitive, where $r_{\mathrm{der}}(x,y)=(y,\theta_y(x))$.
\end{enumerate}
If these conditions fail, there exist a prime $p$, an ideal $I$ of finite index in $G$ and a sub-skew brace $H$ of $G$ containing $I$ such that $H/I$ is the trivial skew brace on $C_p\times C_p$. In particular, if $(X,r)$ is injective and $|X|>1$, its structure skew brace has such a finite section.
\end{mainthm}

By (3) and (10), if $(X,r_{\mathrm{der}})$ is indecomposable, then $\mathcal S(X,r_{\mathrm{der}})$ is distributive if and only if $\mathcal L(G(X,r))$ is distributive. Equivalently, by (12), the diagonal permutation of the derived solution is a cycle of length $|X|$. Neither requirement in (9) or (10) can be omitted, and the transitivity requirement in (8) is essential (see Example~\ref{ex:independence-D}). The implication from (9) to (6) also follows from \cite[Theorem 6.2]{JKAV}. The derived solution cannot be replaced by the original solution in (11): there are permutation solutions of the same cardinality with isomorphic subsolution lattices for which the corresponding structure skew brace lattices are respectively distributive and non-distributive (Example~\ref{ex:solution-lattice}). Note also that if $\mathcal S(X,r_{\mathrm{der}})$ is distributive and has $k$ atoms, then $(G(X,r),+)\simeq\mathbb Z^k$ (Proposition~\ref{prop:derived-lattice}). 

\section{Preliminaries and the divisor-order property}

A skew brace is a triple $(B,+,\circ)$, where $(B,+)$ and $(B,\circ)$ are groups and $a\circ(b+c)=a\circ b-a+a\circ c$ for all $a,b,c\in B$. Their common identity is denoted by $0$. We put $\lambda_a(b)=-a+a\circ b$ and $a*b=\lambda_a(b)-b$. The map $\lambda:(B,\circ)\to\Aut(B,+)$ is a group homomorphism. A sub-skew brace is a subgroup of both underlying groups; it is an ideal if it is normal in both groups and invariant under all $\lambda_a$. We write $\genbrace{X}$ for the sub-skew brace generated by a subset $X$ of $B$ and simply $\genbrace{x}$ when $X=\{x\}$. A skew brace is one-generated if it is generated by a single element in this sense (including the zero skew brace).

We use the conventions $\Soc(B)=\ker\lambda\cap Z(B,+)$ and $\zeta(B)=\{z\in\Soc(B):B*z=0\}$. A skew brace is centrally nilpotent if its upper central series reaches the whole skew brace after finitely many steps. We call $B$ supersoluble if it has a finite series of ideals $0=I_0<I_1<\ldots<I_n=B$ such that every factor has prime order or is infinite cyclic and contained in $\Soc(B/I_{i-1})$. Supersolubility is inherited by sub-skew braces and homomorphic images: intersect a series with a sub-skew brace, or take its images under the quotient map, and discard repetitions.

We call a skew brace abelian if it is trivial and its additive group is abelian. A skew brace $B$ is weakly soluble if it has a finite series $0=I_0\leq I_1\leq\ldots\leq I_n=B$ such that $I_j$ is an ideal of $I_{j+1}$ and $I_{j+1}/I_j$ is abelian for every $j$ (see, for instance, \cite{Idealisation}). If all terms are ideals of $B$, then $B$ is soluble. Weak solubility is inherited by homomorphic images, by taking the images of the terms of a weakly soluble series. In particular, every finite supersoluble skew brace is soluble and hence weakly soluble.

For a positive integer $n$, let $\pi(n)$ be the set of prime divisors of $n$ and, for each prime $p$, let $n_p$ denote the $p$-part of $n$. For a prime $p$, a Sylow $p$-sub-skew brace of a finite skew brace is a sub-skew brace of order $|B|_p$, the largest power of $p$ dividing $|B|$. Such sub-skew braces exist in every finite skew brace by the Sylow Theorem \cite{BPP,Truman}; in particular, Cauchy's theorem holds. We also use the Schur--Zassenhaus existence theorem for skew braces \cite{Damele,FT}: an ideal whose order is coprime to its index has a sub-skew brace complement. If $B$ is finite and supersoluble and $p$ is the largest prime divisor of $|B|$, the Sylow $p$-sub-skew brace is an ideal and is the unique Sylow $p$-subgroup of each underlying group \cite[Theorem 3.11]{SS}. A finite supersoluble skew brace of prime-power order is centrally nilpotent \cite{SS}. In particular its centre is non-zero when the skew brace is non-zero.

\begin{lem}\label{lem:nesting}
Let $B$ satisfy $\U$. If $d\mid m\mid |B|$, then $B_d\leq B_m$.
\end{lem}

\begin{proof}
Write $d=\prod_{r\in\pi(d)}r^{a_r}$. For each $r\in\pi(d)$, the skew
brace $B_d$ contains a sub-skew brace of order $r^{a_r}$ by the Sylow Theorem, and
by uniqueness in $B$ this sub-skew brace is $B_{r^{a_r}}$. Since
$r^{a_r}\mid m$, a Sylow $r$-sub-skew brace of $B_m$ contains a sub-skew brace of order $r^{a_r}$ by repeated application of Lemma~\ref{lem:p-index-ideal}. Hence $B_{r^{a_r}}\leq B_m$.

Thus $B_m$ contains, for every $r\in\pi(d)$, a Sylow $r$-subgroup of
$(B_d,+)$. The subgroup of $(B_d,+)$ generated by these Sylow subgroups
has order divisible by each $r^{a_r}$, hence by $d$; since it is
contained in $(B_d,+)$, it is all of $(B_d,+)$. Therefore $B_d\leq B_m$.
\end{proof}

\begin{lem}\label{lem:inheritance}
Let $B$ satisfy $\U$. If $m\mid |B|$, then $B_m$ satisfies
$\U$. If $I$ is an ideal of $B$, then $B/I$ satisfies
$\U$.
\end{lem}

\begin{proof}
Let $e\mid m$. By Lemma~\ref{lem:nesting}, $B_e\leq B_m$. If $S$ is any
sub-skew brace of $B_m$ of order $e$, then $S$ is also a sub-skew brace
of $B$ of order $e$, whence $S=B_e$. Thus $B_m$ satisfies $\U$.

Now let $I$ be an ideal of $B$. Since $I$ is a sub-skew brace of $B$, we
have $I=B_{|I|}$. Let $e\mid |B/I|$. By nesting,
$I=B_{|I|}\leq B_{|I|e}$, so $B_{|I|e}/I$ is a sub-skew brace of $B/I$
of order $e$. Conversely, if $X/I$ is any sub-skew brace of $B/I$ of
order $e$, then $X$ is a sub-skew brace of $B$ of order $|I|e$, hence
$X=B_{|I|e}$. Therefore $B/I$ satisfies $\U$.
\end{proof}

\begin{lem}\label{lem:primeindex}
Let $A$ be a finite skew brace, and let $p$ be the smallest prime
divisor of $|A|$. If $H$ is a sub-skew brace of $A$ with $|A:H|=p$, then
$H$ is an ideal of $A$.
\end{lem}

\begin{proof}
The subgroup $H$ has index $p$ in both $(A,+)$ and $(A,\circ)$; since
$p$ is the smallest prime divisor of $|A|$, the usual group-theoretic
index lemma gives $H\unlhd(A,+)$ and $H\unlhd(A,\circ)$.

It remains to prove $\lambda_a(H)=H$ for every $a\in A$. Let $a\in A$
and $h\in H$. Since $H\unlhd(A,\circ)$, there exists $c\in H$ such that
$a\circ h=c\circ a$. Hence $a+\lambda_a(h)=c+\lambda_c(a)$. For
$c\in H$, the map $\lambda_c$ induces an automorphism of the quotient
$(A,+)/H$, of order $p$. Thus we get a homomorphism
$(H,\circ)\to\operatorname{Aut}((A,+)/H)$. The target has order $p-1$,
whereas every prime divisor of $|H|=|A|/p$ is at least $p$; hence this
homomorphism is trivial. Therefore $\lambda_c(a)+H=a+H$. Reducing
$a+\lambda_a(h)=c+\lambda_c(a)$ modulo $H$ gives
$a+\lambda_a(h)+H=a+H$, so $\lambda_a(h)\in H$. Since $\lambda_a$ is
bijective, $\lambda_a(H)=H$. Thus $H$ is an ideal of $A$.
\end{proof}

\begin{lem}\label{lem:external}
Let $B$ be a finite skew brace, let $M$ be an ideal of $B$, and let
$L$ be an ideal of $M$. Assume that $L$ is the unique sub-skew brace of
$M$ of order $|L|$. Then $\lambda_b(L)=L$ for every $b\in B$, and
$L\unlhd(B,+)$.
\end{lem}

\begin{proof}
Fix $b\in B$ and put $S=\lambda_b(L)$. Since $M$ is an ideal of $B$,
$S$ is an additive subgroup of $M$. We prove that $S$ is a sub-skew
brace of $M$. Let $m\in M$. Since $M\unlhd(B,\circ)$, we have
$b^{-1_\circ}\circ m\circ b\in M$, and
$\lambda_m\lambda_b=\lambda_b\lambda_{b^{-1_\circ}\circ m\circ b}$.
Since $L$ is an ideal of $M$, it follows that
$\lambda_m(S)=S$ for every $m\in M$. Hence, if $x,y\in S$, then
$x\circ y=x+\lambda_x(y)\in S$; as $S$ is finite and additively closed,
$S$ is a sub-skew brace of $M$. By uniqueness, $S=L$. Thus
$\lambda_b(L)=L$ for every $b\in B$.

Now put $T=b+L-b$. Since $M\unlhd(B,+)$, $T$ is an additive subgroup of
$M$. Let $m\in M$. Since $L$ is an ideal of $M$, $\lambda_m(L)=L$.
Moreover, $\lambda_m$ acts trivially on $B/M$, because $m\in M$; hence
$\lambda_m(b)=b+u$ for some $u\in M$. Since $L\unlhd(M,+)$, we get
$u+L-u=L$. Therefore
$\lambda_m(T)=\lambda_m(b)+L-\lambda_m(b)=b+L-b=T$. Thus $T$ is stable
under all $\lambda_m$, $m\in M$, and the same closure argument as above
shows that $T$ is a sub-skew brace of $M$. By uniqueness, $T=L$.
Therefore $b+L-b=L$ for every $b\in B$, so $L\unlhd(B,+)$.
\end{proof}

\begin{lem}\label{lem:central}
Let $B$ be a finite skew brace, let $P$ be an ideal of $B$, and let
$L$ be a sub-skew brace of $P$. Assume that $L\leq Z(P,+)$, $L*P=0$,
$P*L=0$, and that $L$ is the unique sub-skew brace of $P$ of order
$|L|$. Then $L$ is an ideal of $B$.
\end{lem}
\begin{proof}
The assumptions imply that $L$ is an ideal of $P$: additively it is
central, it is $\lambda_P$-invariant because $P*L=0$, and it is normal
in $(P,\circ)$ because for $p\in P$ and $l\in L$ one has
$p\circ l=p+l=l+p=l\circ p$. By Lemma~\ref{lem:external},
$\lambda_b(L)=L$ for every $b\in B$, and $L\unlhd(B,+)$.

It remains to prove $L\unlhd(B,\circ)$. Fix $b\in B$ and put
$C=b^{-1_\circ}\circ L\circ b$. Since $P\unlhd(B,\circ)$, $C$ is a
subgroup of $(P,\circ)$ of order $|L|$. We prove that $C$ is also an
additive subgroup of $P$.

For $l\in L$, define $t_l\in P$ by $\lambda_l(b)=b+t_l$. This is
possible because $l\in P$ and $P$ is an ideal of $B$, so $\lambda_l$
acts trivially on $B/P$. Since $L*P=0$ and $L*L=0$, for
$l_1,l_2\in L$ we have
$\lambda_{l_1+l_2}(b)=\lambda_{l_1}\lambda_{l_2}(b)
=b+t_{l_1}+t_{l_2}$; hence $l\mapsto t_l$ is a homomorphism
$(L,+)\to(P,+)$.

For this fixed $b$, define $\mu_b(l)=-b+l+b$. Since $L\unlhd(B,+)$,
$\mu_b$ is an automorphism of $(L,+)$ and $l+b=b+\mu_b(l)$. Set
$Y=\{\mu_b(l)+t_l\mid l\in L\}$. The map
$l\mapsto \mu_b(l)+t_l$ is a homomorphism: indeed, both summands are
homomorphisms and $\mu_b(L)\leq L\leq Z(P,+)$. Thus $Y$ is an additive
subgroup of $P$.

For $l\in L$, put $c_l=b^{-1_\circ}\circ l\circ b$. Then
$b\circ c_l=l\circ b$. Hence
$b+\lambda_b(c_l)=l+\lambda_l(b)=l+b+t_l=b+\mu_b(l)+t_l$, and so
$\lambda_b(c_l)=\mu_b(l)+t_l$. Therefore $\lambda_b(C)=Y$. Since
$\lambda_b$ is an automorphism of $(B,+)$, $C$ is an additive subgroup
of $P$.

Thus $C$ is both an additive subgroup and a multiplicative subgroup of
$P$, hence a sub-skew brace of $P$. Since $|C|=|L|$ and $L$ is the
unique sub-skew brace of $P$ of that order, $C=L$. Therefore
$b^{-1_\circ}\circ L\circ b=L$ for every $b\in B$, so
$L\unlhd(B,\circ)$. Together with $L\unlhd(B,+)$ and
$\lambda_b(L)=L$ for every $b\in B$, this proves that $L$ is an ideal
of $B$.
\end{proof}

\begin{proof}[Proof of Theorem~\ref{thm:A}]
We first establish supersolubility by induction on $|B|$, the cases $|B|=1$ and $|B|$ prime being clear. Let $q$ be the smallest prime divisor of $|B|$ and put $H=B_{|B|/q}$. By Lemmas~\ref{lem:primeindex} and \ref{lem:inheritance}, $H$ is an ideal of $B$ with property $\U$, so $H$ is supersoluble by induction. Let $p$ be the largest prime divisor of $|H|$. The Sylow $p$-sub-skew brace $P$ of $H$ is an ideal of $H$ and is characteristic in both underlying groups of $H$. Since $H$ is an ideal of $B$, normality in the two groups and $\lambda$-invariance of $P$ follow from these characteristic properties. Thus $P$ is an ideal of $B$.

The skew brace $P$ is supersoluble, and since it has prime-power order, it is centrally nilpotent. Its non-zero centre contains a sub-skew brace $L$ of order $p$. As $B$ has property $\U$, this sub-skew brace is unique. By Lemma~\ref{lem:central}, $L$ is an ideal of $B$. By Lemma~\ref{lem:inheritance}, $B/L$ has property $\U$ and is supersoluble by induction. Lifting a series from $B/L$ and adjoining $0<L$ proves supersolubility of $B$.

We next establish the lattice assertion. By Lemma~\ref{lem:nesting}, $d\mid e$ implies $B_d\leq B_e$, and the converse follows from Lagrange's theorem. Hence the map $d\mapsto B_d$ is an order isomorphism and therefore a lattice isomorphism. In particular, writing $g=\gcd(d,e)$ and $l=\operatorname{lcm}(d,e)$, we have $B_d\cap B_e=B_g$ and $B_d\vee B_e=B_l$. Both $B_d+B_e$ and $B_d\circ B_e$ lie in $B_l$ and have cardinality $de/g=l$, so both sets equal $B_l$.

Finally, let $d=p_1^{a_1}\ldots p_r^{a_r}$, where $p_1,\ldots,p_r$ are distinct primes. The maximal proper sub-skew braces of $B_d$ are precisely $B_{d/p_i}$ for $1\leq i\leq r$. By the lattice assertion, for every non-empty subset $E$ of $\{1,\ldots,r\}$ we have $\bigcap_{i\in E} B_{d/p_i}= B_{d/\prod_{i\in E}p_i}$.
An element generates $B_d$ if and only if it lies outside the union of its maximal proper sub-skew braces. Inclusion--exclusion therefore gives the exact number of generators:
$$\left|B_d\setminus\bigcup_{i=1}^r B_{d/p_i}\right|=d\prod_{i=1}^r\left(1-\frac1{p_i}\right)=\varphi(d).$$
For $d=1$, the zero element generates the zero sub-skew brace and $\varphi(1)=1$. This completes the proof.
\end{proof}

\section{Hereditary one-generation and distributivity}

The next observations describe complements of ideals of prime order. They are useful independently of supersolubility.

\begin{lem}\label{lem:scaling-prime-ideal}
Let $M$ be a finite skew brace, let $L$ be an ideal of $M$ of prime
order $p$, and let $S$ be a skew brace complement of $L$ in $M$. For
$c\in\mathbb F_p$, define $\mu_c:M\to M$ by writing each element
uniquely as $a+x$, with $a\in L$ and $x\in S$, and setting
$\mu_c(a+x)=ca+x$. Then $\mu_c$ is an endomorphism of the skew brace
$M$. If $c\neq0$, then $\mu_c$ is an automorphism.
\end{lem}

\begin{proof}
Since $|L|=p$, the skew brace $L$ is trivial, and we identify its
additive and multiplicative groups with the additive group of
$\mathbb F_p$. Since $L$ is an ideal and $S$ is a complement, both
groups decompose as semidirect products: $(M,+)=L\rtimes S$ and
$(M,\circ)=L\rtimes S$.

For the additive group, write $(a+x)+(b+y)=a+\alpha_x(b)+(x+y)$, where
$\alpha:S\to\operatorname{Aut}(L,+)$ is the conjugation action. Since
multiplication by $c$ commutes with every automorphism of $L\simeq C_p$,
we get $\mu_c((a+x)+(b+y))=\mu_c(a+x)+\mu_c(b+y)$. Hence $\mu_c$ is an
endomorphism of $(M,+)$.

We compare the two decompositions. Fix $x\in S$. Since $L$ is an ideal,
the additive coset $L+x$ and the multiplicative coset $L\circ x$ are
both the full preimage of $x+L$ in $M/L$. Thus, for each $a\in L$, there
is a unique $\varphi_x(a)\in L$ such that $a\circ x=\varphi_x(a)+x$.
We claim that $\varphi_x$ is additive. Indeed, since $L$ is an ideal,
write $\lambda_a(x)=h_x(a)+x$ with $h_x(a)\in L$. Since $L$ is trivial,
$\lambda_{a+b}=\lambda_a\lambda_b$ for $a,b\in L$, and the restriction
of every $\lambda_a$, $a\in L$, to $L$ is trivial; hence $h_x$ is
additive. Thus $\varphi_x(a)=a+h_x(a)$ is additive. It is bijective
because $a\mapsto a\circ x$ maps $L$ bijectively onto $L\circ x=L+x$.
Therefore $\varphi_x\in\operatorname{Aut}(L,+)$, and so
$\varphi_x(ca)=c\varphi_x(a)$.

It follows that $\mu_c$ also scales the $L$-coordinate in the
multiplicative decomposition: if $m=a\circ x$, then
$m=\varphi_x(a)+x$, so $\mu_c(m)=c\varphi_x(a)+x=\varphi_x(ca)+x=(ca)\circ x$.
Now write $(a\circ x)\circ(b\circ y)=(a+\beta_x(b))\circ(x\circ y)$,
where $\beta:S\to\operatorname{Aut}(L,\circ)=\operatorname{Aut}(L,+)$
is the multiplicative conjugation action. Since multiplication by $c$
commutes with every $\beta_x$, $\mu_c$ is an endomorphism of
$(M,\circ)$. Thus $\mu_c$ is a skew brace endomorphism. If $c\neq0$,
then $\mu_c$ is bijective on the decomposition $L\rtimes S$, hence it
is an automorphism.
\end{proof}

\begin{lem}\label{lem:complement-obstruction}
Let $M$ be a finite skew brace, and let $L$ be an ideal of $M$ of prime order $p$. If $L$ has two distinct sub-skew brace complements in $M$, then $M$ is not one-generated and $\mathcal L(M)$ is not distributive.
\end{lem}
\begin{proof}
Let $S$ and $T$ be two distinct complements of $L$. In the additive decomposition $M=L+S$, there is a unique map $\theta:S\to L$ such that $T=\{\theta(x)+x:x\in S\}$. By Lemma~\ref{lem:scaling-prime-ideal}, for every $c\in\mathbb F_p$ the set $T_c=\{c\theta(x)+x:x\in S\}$ is a proper sub-skew brace of $M$, and $T_0=S$.

Suppose that $z=a+x$, where $a\in L$ and $x\in S$, generates $M$. Its image in $M/L\simeq S$ generates $S$, so $\theta(x)\neq0$: otherwise $x\in S\cap T$ would imply $S\leq T$. Since $L\simeq C_p$, there is $c\in\mathbb F_p$ with $a=c\theta(x)$. But then $z\in T_c<M$, a contradiction. Thus $M$ is not one-generated.

Also $L\cap S=L\cap T=0$, whereas $S\vee T=M$. Indeed, take $x\in S$ with $\theta(x)\neq0$; then the sub-skew brace generated by $S$ and $T$ contains $\theta(x)=(\theta(x)+x)-x$, so contains $L$. Hence $L\cap(S\vee T)=L\neq0=(L\cap S)\vee(L\cap T)$,
which proves that $\mathcal L(M)$ is not distributive.
\end{proof}

\begin{lem}\label{lem:hereditary}
Each of the following properties of a skew brace is inherited by sub-skew braces and homomorphic images:
\begin{enumerate}
\item every sub-skew brace is one-generated;
\item the lattice of sub-skew braces is distributive.
\end{enumerate}
\end{lem}
\begin{proof}
For (1), inheritance by sub-skew braces is immediate; for a quotient, take the image of a generator of the full preimage of any given sub-skew brace. For (2), the lattice of sub-skew braces of a sub-skew brace $S$ is the interval $[0,S]$ of the original lattice, and the lattice of sub-skew braces of a quotient by an ideal $I$ is isomorphic to the interval $[I,B]$. Distributivity is inherited by intervals.
\end{proof}

\begin{lem}\label{lem:p-case-one-generated}
Let $P$ be a finite supersoluble skew brace of prime-power order $p^n$. If either every sub-skew brace of $P$ is one-generated or $\mathcal L(P)$ is distributive, then $P$ has property $\U$. If $P\neq0$, its unique sub-skew brace of order $p$ is contained in $\zeta(P)$.
\end{lem}
\begin{proof}
We may assume $P\neq0$. Since $P$ is centrally nilpotent, there is a sub-skew brace $L\leq\zeta(P)$ of order $p$. Suppose that there is another sub-skew brace $Q$ of order $p$. Then $L+Q$ is a trivial skew brace with additive group isomorphic to $C_p\times C_p$. Indeed, $L$ and $Q$ are trivial, and $L$ is central with all mixed star products zero. This skew brace is not one-generated and its sub-skew brace lattice is not distributive (it contains the three lines generated by $(1,0)$, $(0,1)$ and $(1,1)$). Either hypothesis therefore gives a contradiction.

Thus $L$ is unique and is an ideal of $P$. The assertion follows by induction on $|P|$: by Lemma~\ref{lem:hereditary}, $P/L$ satisfies the same hypothesis, so has property $\U$. By Cauchy's theorem, every non-zero sub-skew brace of $P$ contains $L$. Sub-skew braces containing $L$ correspond to sub-skew braces of $P/L$, which proves both existence and uniqueness for every divisor order.
\end{proof}

\begin{lem}\label{lem:p-index-ideal}
Every non-zero finite skew brace of prime-power order $p^n$ has an ideal of index $p$.
\end{lem}
\begin{proof}
Let $P$ be such a skew brace and consider the finite $p$-group $E=(P,+)\rtimes_\lambda(P,\circ)$. Choose a maximal subgroup $M$ of $E$ containing the second factor $\{0\}\times(P,\circ)$, which is proper in $E$. Set $H=\{h\in P:(h,0)\in M\}$. Then $H$ is an additive subgroup invariant under $\lambda(P)$ and $M=(H,+)\rtimes_\lambda(P,\circ)$. In particular, $H$ is a sub-skew brace and $|P:H|=|E:M|=p$. Lemma~\ref{lem:primeindex} now gives that $H$ is an ideal of $P$.
\end{proof}

\begin{lem}\label{lem:p-distributive}
Let $P$ be a finite skew brace of prime-power order. If $\mathcal L(P)$ is distributive, then $P$ is supersoluble and has property $\U$.
\end{lem}
\begin{proof}
We proceed by induction on $|P|$, the cases $|P|=1$ and $|P|=p$ being immediate. By Lemma~\ref{lem:p-index-ideal}, there is an ideal $H$ of $P$ of index $p$. As $\mathcal L(H)$ is distributive, induction gives that $H$ is supersoluble and has property $\U$. Thus $H$ is centrally nilpotent, and its unique sub-skew brace $L$ of order $p$ lies in $\zeta(H)$. By Lemma~\ref{lem:central}, $L$ is an ideal of $P$. The lattice $\mathcal L(P/L)$ is distributive by Lemma~\ref{lem:hereditary}, so $P/L$ is supersoluble by induction. Since $|L|=p$, it follows that $P$ is supersoluble. Lemma~\ref{lem:p-case-one-generated} now gives property $\U$ for $P$.
\end{proof}

\begin{lem}\label{lem:sylow-distributive}
Let $B$ be a finite skew brace with distributive sub-skew brace lattice. For each prime $p$ dividing $|B|$, let $P_p$ be a Sylow $p$-sub-skew brace of $B$. Every sub-skew brace $S$ of $B$ satisfies
$$S=\bigvee_{p\mid |B|}(S\cap P_p),\qquad |S|=\prod_{p\mid |B|}|S\cap P_p|.$$
In particular, $P_p$ contains every sub-skew brace of $p$-power order of $B$.
\end{lem}
\begin{proof}
The Sylow sub-skew braces exist by the Sylow Theorem \cite{BPP,Truman}. Their join has order divisible by each $|B|_p$ and hence equals $B$. Distributivity gives $S=S\cap\bigvee_pP_p=\bigvee_p(S\cap P_p)$. If $S$ has $p$-power order, its intersection with every $P_q$ for $q\neq p$ is zero, so $S\leq P_p$. For arbitrary $S$, apply the Sylow Theorem to $S$: a Sylow $p$-sub-skew brace of $S$ lies in $P_p$, so $S\cap P_p$ has order $|S|_p$. This proves the order identity.
\end{proof}

\begin{lem}\label{lem:weakly-soluble}
Let $B$ be a finite weakly soluble skew brace. If either every sub-skew brace of $B$ is one-generated or $B$ has at most one sub-skew brace of order $p^k$ for every prime $p$ and every positive integer $k$, then $B$ is supersoluble.
\end{lem}
\begin{proof}
We proceed by induction on $|B|$. If $B$ is abelian, either hypothesis implies that $(B,+)$ is cyclic, and the assertion follows. Otherwise, a weakly soluble series of $B$, after discarding repetitions, provides a non-zero proper weakly soluble ideal $I$ of $B$. Each of the two hypotheses is inherited by sub-skew braces, so $I$ is supersoluble by induction. Let $p$ be the largest prime divisor of $|I|$ and $P$ its Sylow $p$-sub-skew brace. By supersolubility, $P$ is the unique Sylow $p$-subgroup of each underlying group of $I$. Hence $P$ is an ideal of $B$: it is characteristic in both underlying groups of $I$, which are normal in the corresponding groups of $B$, and it is invariant under every $\lambda_b$.

Since $P$ is centrally nilpotent, it contains a sub-skew brace $L$ of order $p$ in $\zeta(P)$. Under the generation hypothesis, $L$ is unique by Lemma~\ref{lem:p-case-one-generated}; under the prime-power uniqueness hypothesis this is immediate. Lemma~\ref{lem:central} gives that $L$ is an ideal of $B$.

In the first case, every sub-skew brace of $B/L$ is one-generated by Lemma~\ref{lem:hereditary}. In the second case, let $H/L$ and $K/L$ be sub-skew braces of $B/L$ of the same order $q^k$, where $q$ is prime. If $q=p$, uniqueness in $B$ gives $H=K$, since $|H|=|K|=p^{k+1}$. If $q\neq p$, the Schur--Zassenhaus theorem \cite{Damele,FT} gives complements $S$ and $T$ of $L$ in $H$ and $K$, respectively. Both have order $q^k$, whence $S=T$ by hypothesis. Thus $H=L+S=L+T=K$. Consequently, the prime-power uniqueness hypothesis is inherited by $B/L$ as well.

In either case, $B/L$ is weakly soluble and satisfies the corresponding hypothesis, so it is supersoluble by induction. Since $|L|=p$, the same is true of $B$.
\end{proof}

\begin{proof}[Proof of Theorem~\ref{thm:B}]
Theorem~\ref{thm:A} gives all implications from (1), as well as the supersolubility assertion, and (5) implies (3) since divisor lattices are distributive.

Suppose (3) holds. We may assume $B\neq0$. By Lemma~\ref{lem:p-distributive}, every Sylow sub-skew brace $P_p$ satisfies $\U$. Let $d$ divide $|B|$ and, for each prime $p$ dividing $|B|$, let $Q_p$ be the unique sub-skew brace of $P_p$ of order $d_p$, the $p$-part of $d$. Put $B_d=\bigvee_p Q_p$. Distributivity and $P_p\cap P_q=0$ for $p\neq q$ give $B_d\cap P_p=Q_p$ for each $p$. Lemma~\ref{lem:sylow-distributive} yields
$$|B_d|=\prod_{p\mid |B|}|Q_p|=d.$$
If $T$ is any sub-skew brace of order $d$, the same lemma gives $|T\cap P_p|=d_p$. By uniqueness in $P_p$, we have $T\cap P_p=Q_p$, so $T=\bigvee_p Q_p=B_d$. This proves (1), without assuming supersolubility.

Now suppose (2) holds. Lemma~\ref{lem:weakly-soluble} gives that $B$ is supersoluble. We proceed by induction on $|B|$. The case $B=0$ is clear. Let $p$ be the largest prime divisor of $|B|$ and $P$ the Sylow $p$-sub-skew brace. By supersolubility, $P$ is an ideal and the unique Sylow $p$-subgroup of both underlying groups. By Lemma~\ref{lem:p-case-one-generated}, $P$ has a unique sub-skew brace $L$ of order $p$, contained in $\zeta(P)$. It follows from Lemma~\ref{lem:central} that $L$ is an ideal of $B$.

The quotient $B/L$ is supersoluble and all its sub-skew braces are one-generated, by Lemma~\ref{lem:hereditary}, so it has property $\U$ by induction. Fix a divisor $d$ of $|B|$. If $p\mid d$, any sub-skew brace of $B$ of order $d$ contains a sub-skew brace of order $p$, by Cauchy's theorem, and hence contains $L$. The required existence and uniqueness follow by taking the full preimage of the unique sub-skew brace of order $d/p$ of $B/L$.

If $p\nmid d$, let $M$ be the full preimage of the unique sub-skew brace of order $d$ of $B/L$. Any sub-skew brace of $B$ of order $d$ lies in $M$ and is a complement to $L$ there. Conversely, every complement to $L$ in $M$ has order $d$. Such a complement exists by the Schur--Zassenhaus theorem \cite{Damele,FT} and is unique by Lemma~\ref{lem:complement-obstruction}, since $M$ is one-generated. Thus $B$ has property $\U$.

It remains to show that (4) implies (1). Again, Lemma~\ref{lem:weakly-soluble} gives that $B$ is supersoluble. First, every finite supersoluble skew brace has a sub-skew brace of each divisor order: induct on the order of the skew brace, taking an ideal of prime order $p$, passing to the quotient by this ideal and taking full preimages if $p$ divides the prescribed order, or applying Schur--Zassenhaus to the appropriate full preimage otherwise. Now let $S,T$ be sub-skew braces of the same order $d$. For every prime $p\mid d$, both contain a Sylow $p$-sub-skew brace of order $d_p$. By (4) these sub-skew braces coincide. Together they generate $S$ and $T$, since their generated sub-skew brace has order divisible by all the pairwise coprime numbers $d_p$. Thus $S=T$ and (1) follows.
\end{proof}

\begin{cor}
Let $B$ be a finite supersoluble skew brace. Then $B$ fails to have property $\U$ if and only if there are ideals $I$ of $B$ and sub-skew braces $M$ of $B/I$ such that either $M$ is a trivial skew brace with additive group isomorphic to $C_p\times C_p$ for some prime $p$, or $M$ contains an ideal of prime order with two distinct sub-skew brace complements.
\end{cor}
\begin{proof}
Both types of sub-skew braces violate the conditions in Theorem~\ref{thm:B}. Conversely, suppose no such configuration exists in any quotient of $B$. The same absence holds in every quotient of $B$ by an ideal. Induct on $|B|$. The largest Sylow sub-skew brace $P$ is centrally nilpotent. As in Lemma~\ref{lem:p-case-one-generated}, two distinct sub-skew braces of order $p$ in $P$, one central, would give the first configuration. Hence $P$ has a unique sub-skew brace $L$ of order $p$ in its centre. Lemma~\ref{lem:central} makes $L$ an ideal of $B$. Now $B/L$ has property $\U$ by induction, and the absence of the second configuration makes the complements in each coprime-order lifting unique. The proof of Theorem~\ref{thm:B} then yields $\U$ for $B$.
\end{proof}

\section{Examples and limitations}
\label{sec:examples}

\begin{example}
Theorem~\ref{thm:A} does not imply that the additive or
multiplicative Sylow groups are cyclic.

Let $p$ be an odd prime, and let $R=\mathbb F_p t\oplus \mathbb F_p t^2$ with multiplication determined by $t^3=0$. The associated radical-ring
brace has addition the usual addition of $R$ and circle operation $x\circ y=x+y+xy$.
Then $|R|=p^2$.

We claim that $R$ satisfies $\U$. The only non-trivial proper
divisor of $|R|$ is $p$. Let $u=at+bt^2\neq 0$. If $a\neq 0$, then $u^2=a^2t^2\notin \langle u\rangle_+$,
so the additive subgroup $\langle u\rangle_+$ is not closed under the
ring product and hence is not a sub-skew brace. If $a=0$, then
$\langle u\rangle_+=\langle t^2\rangle_+$, which is closed under the
product. Thus $R$ has a unique sub-skew brace of order $p$, namely
$\mathbb F_p t^2$. Therefore $R$ satisfies $\U$.

Moreover, $R$ is generated by $t$ as a skew brace, since $t*t=t^2$. However, $(R,+)\simeq C_p\times C_p$.
Also, since $R^3=0$ and $p$ is odd, the group $(R,\circ)$ has exponent
$p$ and order $p^2$, hence $(R,\circ)\simeq C_p\times C_p$.
Thus $R$ is one-generated as a skew brace, but neither its additive nor
its multiplicative group is cyclic.
\end{example}

\begin{example}
Let $B=\mathbb Z/7\mathbb Z\times\mathbb Z/3\mathbb Z\times
\mathbb Z/2\mathbb Z$. We write the elements of $B$ as triples
$(i,j,\varepsilon)$, with $i$ modulo $7$, $j$ modulo $3$, and
$\varepsilon$ modulo $2$. Define
$(i,j,\varepsilon)+(i',j',\varepsilon')=(i+i',j+(-1)^\varepsilon j',
\varepsilon+\varepsilon')$ and
$(i,j,\varepsilon)\circ(i',j',\varepsilon')=(i+(-1)^\varepsilon2^ji',
j+j',\varepsilon+\varepsilon')$.

Then $(B,+)\simeq C_7\times S_3$, while
$(B,\circ)\simeq C_7\rtimes C_6$, where $(j,\varepsilon)$ acts on
$C_7$ as multiplication by $(-1)^\varepsilon2^j$. For
$a=(i,j,\varepsilon)$, one has
$\lambda_a(i',j',\varepsilon')=((-1)^\varepsilon2^ji',
(-1)^\varepsilon j',\varepsilon')$. Thus every $\lambda_a$ is an
automorphism of $(B,+)$. Moreover, if $a=(i,j,\varepsilon)$ and
$b=(u,v,\delta)$, then
$\lambda_{a\circ b}(x,y,\eta)=((-1)^{\varepsilon+\delta}2^{j+v}x,
(-1)^{\varepsilon+\delta}y,\eta)=\lambda_a\lambda_b(x,y,\eta)$.
Hence $a\mapsto\lambda_a$ is a homomorphism from $(B,\circ)$ to
$\operatorname{Aut}(B,+)$, and so $B$ is a skew brace.

We claim that $B$ satisfies $\U$. Let $S$ be a sub-skew brace
of $B$. Since $(B,+)\simeq C_7\times S_3$, if $7$ divides $|S|$, then
$S$ contains the unique Sylow $7$-subgroup
$N=\{(i,0,0):i\in\mathbb Z/7\mathbb Z\}$. If $7$ does not divide
$|S|$, then $S$ is contained in
$T=\{(0,j,\varepsilon):j\in\mathbb Z/3\mathbb Z,\varepsilon\in
\mathbb Z/2\mathbb Z\}$. The additive subgroups of $T\simeq S_3$ have
orders $1$, $2$, $3$ and $6$. The subgroup of order $3$ is unique,
namely $T_3=\{(0,j,0):j\in\mathbb Z/3\mathbb Z\}$. Among the three
additive subgroups of order $2$, only
$T_2=\{(0,0,0),(0,0,1)\}$ is closed under $\circ$, since for
$a\neq 0$ in $\mathbb Z/3\mathbb Z$ one has
$(0,a,1)\circ(0,a,1)=(0,2a,0)\neq(0,0,0)$. Hence the sub-skew braces
contained in $T$ are exactly $0$, $T_2$, $T_3$ and $T$.

Now suppose that $7$ divides $|S|$. Then $N\leq S$, and $S/N$ is one of
the sub-skew braces of $B/N$ contained in $(T+N)/N$. The preceding
paragraph gives precisely the possibilities $N$, $N+T_2$, $N+T_3$ and
$N+T$. Therefore the sub-skew braces of $B$ are exactly
$0,T_2,T_3,T,N,N+T_2,N+T_3,B$, of orders $1,2,3,6,7,14,21,42$,
respectively. Thus $B$ has exactly one sub-skew brace of each divisor
order of $42$, and so $B$ satisfies $\U$.

We next determine the ideals of $B$. From the above list, one checks
directly that the ideals are exactly $0$, $N$,
$M=\{(i,j,0):i\in\mathbb Z/7\mathbb Z,\ j\in\mathbb Z/3\mathbb Z\}$,
and $B$. Indeed, $N$ and $M$ are normal in both $(B,+)$ and
$(B,\circ)$, and they are invariant under all maps $\lambda_a$. The
sub-skew braces of orders $2$ and $14$ are not normal in $(B,+)$,
because
$(0,1,0)+(0,0,1)-(0,1,0)=(0,2,1)\notin N+T_2$. The sub-skew braces of
orders $3$ and $6$ are not normal in $(B,\circ)$, because
$(1,0,0)\circ(0,1,0)\circ(1,0,0)^{-1_\circ}=(6,1,0)\notin T$.

We show that $B$ is not centrally nilpotent. If
$z=(i,j,\varepsilon)\in\zeta(B)$, then $z\in Z(B,+)$. Since
$(B,+)\simeq C_7\times S_3$ and $Z(S_3)=1$, this forces
$z=(i,0,0)$. But $B*z=0$ implies that $\lambda_a(z)=z$ for every
$a\in B$. Taking $a=(0,1,0)$, we get
$\lambda_{(0,1,0)}(i,0,0)=(2i,0,0)$, whence $i=0$. Thus
$\zeta(B)=0$, and $B$ is not centrally nilpotent.

Finally, $B$ is not centrally nilpotent-by-centrally nilpotent. Since
the only ideals of $B$ are $0,N,M,B$, it is enough to consider these
four cases. For $I=0$ or $I=B$, one side is $B$, which is not centrally
nilpotent. For $I=N$, the quotient $B/N$ has additive group isomorphic
to $S_3$, whose centre is trivial, hence $\zeta(B/N)=0$ and $B/N$ is not centrally nilpotent. For
$I=M$, if $z=(i,j,0)\in\zeta(M)$, then $z*M=0$ gives
$\lambda_z=\operatorname{id}$, so $j=0$; then $M*z=0$, applied to
$a=(0,1,0)$, gives $(2i,0,0)=(i,0,0)$, and hence $i=0$. Thus
$\zeta(M)=0$, and $M$ is not centrally nilpotent. Therefore there is no
ideal $I$ of $B$ such that both $I$ and $B/I$ are centrally nilpotent.
Consequently, $B$ satisfies $\U$, but is not centrally
nilpotent-by-centrally nilpotent.
\end{example}

\begin{example}\label{ex:order12}
We show that neither hereditary one-generation nor uniqueness at prime-power orders, even when imposed simultaneously, implies weak solubility or property $\U$. Let $A=A_4$, and let $G\leq\operatorname{Sym}(\{1,\ldots,9,a,b,c\})$ be generated by
$$g=(1263)(48ba)(57c9),\qquad h=(145)(278)(39a)(6bc).$$
Then $|G|=12$ and $G\simeq C_3\rtimes C_4$. Define the bijection $\pi:G\to A$ by the following table, in which $1_G$ is the identity of $G$ and $0$ denotes the identity permutation in $A$:
$$\begin{array}{c|c}
 u & \pi(u)\\ \hline
 1_G&0\\
 (16)(23)(4b)(5c)(79)(8a)&(14)(23)\\
 h&(234)\\
 h^{-1}&(243)\\
 (1362)(4ab8)(59c7)&(13)(24)\\
 g&(12)(34)\\
 (1a68)(253c)(49b7)&(132)\\
 (186a)(2c35)(47b9)&(124)\\
 (1967)(243b)(5ac8)&(134)\\
 (1769)(2b34)(58ca)&(123)\\
 (1b564c)(29837a)&(143)\\
 (1c465b)(2a7389)&(142)
\end{array}$$
We denote the usual group operation of $A$ by $+$ and define the second operation by
$$
\sigma\circ\tau=\pi\bigl(\pi^{-1}(\tau)\pi^{-1}(\sigma)\bigr)
\qquad(\sigma,\tau\in A).
$$
With the usual convention that permutations are composed from right to
left, a direct computation shows that $(A,+,\circ)$ is a skew brace.
Its additive group is isomorphic to $A_4$, while its multiplicative group is isomorphic
to $C_3\rtimes C_4$.

The sub-skew braces of $A$ are precisely the zero sub-skew brace, the sub-skew braces $S=\{0,(14)(23)\}$ and $T=\{0,(234),(243)\}$, the Klein four-group $V=\{0,(12)(34),(13)(24),(14)(23)\}$, and $A$ itself. The first is generated by $0$. The others are one-generated, as the following identities show:
$$\begin{gathered}
S=\genbrace{(14)(23)},\qquad T=\genbrace{(234)},\\
V=\genbrace{(12)(34)}=\genbrace{(13)(24)},\\
A=\genbrace{(123)}=\genbrace{(124)}=\genbrace{(132)}\\
=\genbrace{(134)}=\genbrace{(142)}=\genbrace{(143)}.
\end{gathered}$$
Thus every sub-skew brace of $A$ is one-generated.

On the other hand, $A$ is simple as a skew brace. Indeed, let $I$ be a
non-zero ideal of $A$. Since $I$ is a normal subgroup of the additive
group $A_4$, either $I=V$ or $I=A$. But $I=V$ is impossible, because an
ideal is also a normal subgroup of the multiplicative group $(A,\circ)$,
and $V$ is not normal in $(A,\circ)$; for instance
$(234)\circ (13)(24)\circ (234)^{-1_\circ}=(134)\notin V$. Hence
$I=A$, and $A$ is simple.

Since $A$ is simple of composite order, it is not supersoluble. In fact, it is not weakly soluble: the first proper term in a descending series of ideals of successive terms would have to be zero, and $A$ is not abelian. Notice that both underlying groups are soluble. Moreover, there is exactly one sub-skew brace of each of the orders $1,2,3,4,12$, and no sub-skew brace of order $6$. In particular, $A$ has at most one sub-skew brace of every order (and hence of every prime-power order), but does not have property $\U$. Its sub-skew brace lattice is the pentagon $N_5$: the chains $0<S<V<A$ and $0<T<A$ contain all its elements. Thus neither weak solubility hypothesis in Theorem~\ref{thm:B}(2) and (4) can be dropped, even if both of the remaining conditions are assumed. Solubility of both underlying groups cannot replace weak solubility either.
\end{example}

\section{The infinite case}

We begin with a structural observation on centrally nilpotent skew braces. The argument will also explain why the infinite case is substantially more restrictive than the finite one.

\begin{lem}\label{lem:ranktwo}
Let $K$ be a skew brace with a central ideal $A\leq\zeta(K)$ such that $A$ and $K/A$ are infinite cyclic trivial skew braces. Then $K$ has a sub-skew brace admitting a homomorphic image which is a trivial skew brace with additive group isomorphic to $C_2\times C_2$.
\end{lem}
\begin{proof}
Choose $a$ generating $(A,+)$ and $x\in K$ whose image generates $(K/A,+)$. Since $A\leq Z(K,+)$, the additive group of $K$ is free abelian on $a,x$. Also $A\leq\zeta(K)$ implies that $\lambda_a$ is the identity and $\lambda_x(a)=a$. Since $K/A$ is trivial, there is an integer $c$ with $\lambda_x(x)=x+ca$.

For $r,s\in\mathbb Z$, the element $ra+sx$ lies in the same multiplicative coset of $A$ as the $s$-th multiplicative power of $x$. Consequently $\lambda_{ra+sx}=\lambda_x^s$. For all $r,s,u,v\in\mathbb Z$ we obtain
$$(ra+sx)\circ(ua+vx)=(r+u+csv)a+(s+v)x.$$
It follows that the additive subgroup $D=\mathbb Za+2\mathbb Zx$ is also a multiplicative subgroup: the displayed formula is closed on $D$, and solving it for the inverse gives another element of $D$. On $D$ the map $ra+2sx\mapsto (r+2\mathbb Z,s+2\mathbb Z)$ is a surjective homomorphism to the trivial skew brace on $C_2\times C_2$, since the extra term in the multiplicative law is $4csv a$. This proves the assertion.
\end{proof}

\begin{proof}[Proof of Theorem~\ref{thm:C}]
Suppose every sub-skew brace of $B$ is one-generated. By \cite[Theorem 3.42]{SS}, the Fitting ideal of $B$ has finite index and is centrally nilpotent. By \cite[Theorem 3.10]{SS}, $B$ also has an ideal of finite index whose additive group is torsion-free. Intersecting these ideals gives a centrally nilpotent ideal $J$ of finite index with $(J,+)$ torsion-free. Since $B$ is infinite, so is $J$. By \cite[Lemma 3.43]{SS}, there is a series of ideals of $B$, $0=J_0<J_1<\ldots<J_h=J$,
where $J_{i+1}/J_i\leq\Soc(B/J_i)\cap\zeta(J/J_i)$ and each factor is infinite cyclic. If $h\geq2$, then $K=J_2$ and $A=J_1$ satisfy the hypotheses of Lemma~\ref{lem:ranktwo}. This yields a sub-skew brace of $B$ with a non-one-generated homomorphic image, contrary to our hypothesis. Thus $h=1$, so $J$ is infinite cyclic and lies in $\Soc(B)$.

For every positive integer $m$, the subgroup $mJ$ is an ideal of $B$: it is characteristic in both groups of $J$ and invariant under all $\lambda_b$. The quotient $B/mJ$ is finite and supersoluble, and by Lemma~\ref{lem:hereditary} every one of its sub-skew braces is one-generated. Theorem~\ref{thm:B} therefore gives property $\U$ for every such quotient.

We next show that $B$ has no non-zero finite sub-skew brace. Suppose otherwise. By Cauchy's theorem, $B$ contains a sub-skew brace $Q$ of some prime order $p$. In $B/pJ$, the images $J/pJ$ and $(Q+pJ)/pJ$ are sub-skew braces of order $p$: indeed $Q\cap J=0$ because $(J,+)$ is torsion-free. They are distinct, since $Q\not\leq J$. This contradicts property $\U$ in $B/pJ$.

As $J\leq\Soc(B)\leq Z(B,+)$ has finite index in $B$, the group $(B,+)$ is finitely generated and central-by-finite. By Schur's theorem, its commutator subgroup $N$ is finite. The torsion subgroup of the finitely generated abelian group $(B/N,+)$ is finite, and its full preimage $T$ in $(B,+)$ is finite. Moreover, $T$ is precisely the set of all elements of finite additive order in $B$; in particular, it is characteristic in $(B,+)$. Thus $\lambda_b(T)=T$ for every $b\in B$. A finite additive subgroup invariant under all the maps $\lambda_b$ is a sub-skew brace, because $a\circ b=a+\lambda_a(b)$. Consequently $T=0$, since $B$ has no non-zero finite sub-skew brace. In particular $N=0$, so $(B,+)$ is torsion-free abelian. Since it contains an infinite cyclic subgroup of finite index, it is itself infinite cyclic.

Conversely, if $(B,+)\simeq(\mathbb Z,+)$, then the additive group of every sub-skew brace of $B$ is cyclic. Thus every sub-skew brace of $B$ is one-generated.
\end{proof}

\begin{rem}
Under the conditions of Theorem~\ref{thm:C}, every additive subgroup of $B$ is a sub-skew brace, since it is invariant under every automorphism of $(B,+)$. In particular, every non-zero sub-skew brace has finite index in both underlying groups, and the indices coincide. For each positive integer $n$, let $C_n$ be the unique sub-skew brace of index $n$. Then
$$C_m\cap C_n=C_{\operatorname{lcm}(m,n)},\qquad C_m+C_n=C_m\circ C_n=C_{\gcd(m,n)}.$$
In particular, $\mathcal L(B)$ is distributive.
\end{rem}

\section{Structure skew braces of solutions of the Yang--Baxter equation}
\label{sec:YBE}

We recall the relevant facts about structure skew braces. Let $(X,r)$ be a non-empty finite bijective non-degenerate solution, and write $r(x,y)=(\sigma_x(y),\tau_y(x))$. Its structure group is presented by generators $X$ and relations
$$x\circ y=\sigma_x(y)\circ\tau_y(x)\qquad(x,y\in X).$$
It admits a canonical skew brace structure $G=G(X,r)$ whose additive group has generators $X$ and relations
$$x+y=y+\theta_y(x),\qquad \theta_y(x)=\sigma_y(\tau_{\sigma_x^{-1}(y)}(x)).$$
Here $r_{\mathrm{der}}(x,y)=(y,\theta_y(x))$ is the derived solution. It is indecomposable if the group generated by the permutations $\theta_y$, $y\in X$, acts transitively on $X$. We write $\iota:X\to G$ for the canonical map, which is not necessarily injective. The solution is called injective if $\iota$ is injective; in particular, involutive solutions are injective. We refer to \cite{GV,JKAV,LV} for these facts and the construction of the structure skew brace. We use $x$ in place of $\iota(x)$ in the group presentations.

The subsolutions of a finite solution $(Y,s)$ are the subsets $Z$ of $Y$ such that $s(Z\times Z)=Z\times Z$; we include the empty set. They form a lattice $\mathcal S(Y,s)$ under inclusion, with intersections as meets and generated subsolutions as joins. For the derived solution, this is precisely the subrack lattice of the rack with operation $x\triangleleft y=\theta_y(x)$. The lattice of subracks is atomic, and its distributivity is characterized in terms of the quandle of atoms by Saki and Kiani \cite{SK}. We give the finite-rack argument explicitly to identify the resulting generators of the additive structure group.

\begin{prop}\label{prop:derived-lattice}
Let $(X,r)$ be a non-empty finite bijective non-degenerate solution and let $G=G(X,r)$. Put $\mathcal R=\mathcal S(X,r_{\mathrm{der}})$ and let $k$ be the number of atoms of $\mathcal R$. The following conditions are equivalent:
\begin{enumerate}
\item the lattice $\mathcal R$ is distributive;
\item the lattice $\mathcal R$ is Boolean;
\item the orbits of the group generated by the derived permutations $\theta_y$ are exactly the atoms of $\mathcal R$.
\end{enumerate}
If these conditions hold, $(G,+)\simeq\mathbb Z^k$, with a basis given by the images of one representative of each atom. Moreover, the fibres of the canonical map $\iota:X\to G$ are precisely the atoms. In particular, if $(X,r)$ is injective, then $\mathcal R$ is distributive if and only if $(X,r)$ is involutive.
\end{prop}
\begin{proof}
Put $d(x)=\theta_x(x)$. The rack identity gives $\theta_{\theta_z(y)}=\theta_z\theta_y\theta_z^{-1}$ and $d\theta_z=\theta_z d$. In particular, $\theta_{d(x)}=\theta_x$. The map $d$ is a permutation: for $u=\theta_x^{-1}(x)$ we have $\theta_u=\theta_x$ and hence $d(u)=x$. For every $x\in X$, the orbit $A_x$ of $x$ under $d$ is a subrack, since $\theta_y=\theta_x$ for every $y\in A_x$ and the restriction of $\theta_x$ to $A_x$ coincides with that of $d$. Every subrack containing $x$ contains $A_x$. Consequently, the atoms of $\mathcal R$ are precisely the $d$-orbits, and every subrack is their union.

Suppose $\mathcal R$ is distributive. If $A_1,\ldots,A_t$ are distinct atoms, no other atom $A$ can be contained in their join, since otherwise distributivity gives
$$A=A\cap\bigvee_{i=1}^t A_i=\bigvee_{i=1}^t(A\cap A_i)=\varnothing.$$
Thus every union of atoms is a subrack, and $\mathcal R$ is Boolean. If $y$ belongs to an atom $A$ and $D$ is a different atom, then $A\cup D$ is a subrack and $\theta_y$ permutes both $A$ and $A\cup D$. Hence it permutes $D$. It follows that every atom is invariant under every derived permutation. Conversely, $d(x)=\theta_x(x)$, so each $d$-orbit is contained in the orbit of $x$ under the group generated by the $\theta_y$. This proves (3). If (3) holds, every union of atoms is invariant under every $\theta_y$, hence is a subrack; this proves (2), and (2) implies (1).

In the additive presentation of $G$, the relations with $y=x$ give $x=d(x)$, so all elements in each atom have the same canonical image. By (3), $x$ and $\theta_y(x)$ belong to the same atom for all $x,y$. The defining relations therefore reduce exactly to commutativity of the generators indexed by the atoms. More explicitly, mapping each element of $X$ to the corresponding standard basis vector of $\mathbb Z^k$ respects all the defining relations, and the reverse map sends each basis vector to the canonical image of an atom representative. These maps are inverse isomorphisms. In particular the canonical images of different atoms are distinct.

If the solution is injective and $\mathcal R$ is distributive, all atoms are singletons and (3) gives $\theta_y=\operatorname{id}$ for every $y$. This is equivalent to involutivity of $r$: the identity $\sigma_{\sigma_x(y)}(\tau_y(x))=x$ says that the first coordinate of $r^2(x,y)$ is $x$, If $r^2(x,y)=(x,w)$, comparison of the first coordinates of $r^3(x,y)=r(r^2(x,y))=r^2(r(x,y))$ gives $\sigma_x(w)=\sigma_x(y)$, whence $w=y$. Conversely, if $r$ is involutive, its derived solution is the flip and $\mathcal R$ is the power set lattice.
\end{proof}

Two properties are particularly important for our purposes. First, $\Soc(G)$ is an ideal of finite index, and its additive group is a finitely generated abelian group (see \cite[Section 5]{JKAV}). Indeed, the additive structure group is central-by-finite and the image of the lambda action is finite. Secondly, there is a surjective skew brace homomorphism $\deg:G\to\mathbb Z$, where the target is the trivial skew brace, with $\deg(x)=1$ for every $x\in X$. The degree map is well-defined for each group by the homogeneous defining relations, and the two maps agree since the additive degree is invariant under the lambda action (the action of each generator permutes the canonical generators). Thus $\deg$ respects both operations; see also \cite[Example 5.3]{JKAV}.

The following observation applies more generally than to structure skew braces. It isolates the finite obstruction responsible for the rigidity in Theorem~\ref{thm:D}.

\begin{prop}\label{prop:degree-obstruction}
Let $G$ be a skew brace whose socle has finite index and is finitely generated as an additive group. Assume that there is a surjective skew brace homomorphism $\delta:G\to\mathbb Z$, where $\mathbb Z$ is the trivial skew brace. Either $\delta$ is an isomorphism, or there exist a prime $p$, an ideal $I$ of finite index in $G$ and a sub-skew brace $H$ of $G$ containing $I$ such that $H/I$ is the trivial skew brace on $C_p\times C_p$.
\end{prop}
\begin{proof}
Set $S=\Soc(G)$. It is a finitely generated trivial abelian skew brace and $\delta(S)$ has finite index in $\mathbb Z$, so $S$ is infinite. For every positive integer $m$, the subgroup $mS$ is an ideal of finite index in $G$: it is characteristic in both underlying groups of $S$ and invariant under all $\lambda_g$, because the operations coincide on $S$ and $S$ is an ideal of $G$.

Suppose first that $(S,+)$ is not infinite cyclic. By the structure theorem for finitely generated abelian groups, there exists a prime $p$ for which $S/pS$ has dimension at least two over $\mathbb F_p$. Taking $I=pS$ and letting $H$ be the full preimage in $S$ of a two-dimensional subspace of $S/pS$ gives the asserted section.

Suppose now that $(S,+)\simeq\mathbb Z$. The restriction of $\delta$ to $S$ is injective, since $\delta(S)$ has finite index in $\mathbb Z$. For all $g\in G$ and $s\in S$, the elements $\lambda_g(s)$ and $s$ belong to $S$ and satisfy $\delta(\lambda_g(s))=\delta(s)$. Hence $\lambda_g(s)=s$, and therefore $S\leq\zeta(G)$. The ideal $T=\ker\delta$ is finite, since $T\cap S=0$ and its image in $G/S$ is isomorphic to $T$. If $T=0$, then $\delta$ is an isomorphism. Otherwise, Cauchy's theorem for skew braces \cite{BPP,Truman} gives a sub-skew brace $P$ of $T$ of prime order $p$. Since $P\cap S=0$ and $S\leq\zeta(G)$, the set $H=S+P=S\circ P$ is a sub-skew brace, isomorphic to the direct product of the trivial skew braces $S$ and $P$. With $I=pS$, we obtain $H/I\simeq C_p\times C_p$ as trivial skew braces, as required.
\end{proof}

\begin{proof}[Proof of Theorem~\ref{thm:D}]
Apply Proposition~\ref{prop:degree-obstruction} to $\delta=\deg$. If $\deg$ is not an isomorphism, there exist $p$, $I$ and $H$ as in that proposition. The finite-index sub-skew brace $H$ cannot be one-generated, because its image $H/I$ is not one-generated. The interval $[I,H]$ of $\mathcal L(G)$ is isomorphic to the lattice of subspaces of $\mathbb F_p^2$, which contains a diamond $M_3$ and is therefore not distributive. The $p+1$ one-dimensional subspaces of $H/I$ lift to distinct sub-skew braces of the same finite index $p|G:H|$ in $G$. Here indices in either underlying group coincide, since all the sub-skew braces in question contain the ideal $I$ of finite index. Finally, $G/I$ does not have property $\U$, since it contains distinct sub-skew braces of order $p$ (or, equivalently, its lattice is not distributive by Theorem~\ref{thm:B}). Thus none of (1)--(5) holds.

If (7) holds, every sub-skew brace is of the form $n\mathbb Z$ for a non-negative integer $n$, and the non-zero ones are of index $n$. The lattice is distributive, and every finite quotient is a finite cyclic trivial skew brace, so (1)--(5) hold. Consequently (1)--(5) and (7) are equivalent. Also (7) implies (6), and if (6) holds, the surjection $\deg:(G,\circ)\to\mathbb Z$ is an isomorphism of groups. As it is a skew brace homomorphism, it is an isomorphism of skew braces. This proves the equivalence of (6) and (7).

We next establish the characterization in terms of the solution. Suppose (6) holds. The degree map is injective, and all canonical generators have degree $1$, so $\iota(x)=\iota(y)$ for every $x,y\in X$. The left and right actions of the structure group on $X$ extend the maps $x\mapsto\sigma_x$ and $x\mapsto\tau_x$ (the latter is a right action); this follows from the first and third coordinate identities of the Yang--Baxter equation. Hence there are permutations $f,g$ of $X$ with $\sigma_x=f$ and $\tau_x=g$ for all $x\in X$. Substitution in the Yang--Baxter equation yields $fg=gf$. The derived permutations are then all equal to $fg$, so the presentation of $(G,+)$ becomes
$$\langle X\mid x+y=y+fg(x)\quad(x,y\in X)\rangle.$$
Taking $y=x$ gives $x=fg(x)$ in $(G,+)$. The remaining relations impose precisely commutativity among the resulting generators; equivalently, this is a free abelian group on the set of orbits of $fg$. Since $(G,+)\simeq\mathbb Z$, there is a single orbit, and (8) follows. Conversely, if (8) holds, the same presentation shows that $(G,+)\simeq\mathbb Z$ with all canonical generators equal. The degree map is consequently bijective, so (7) holds.

Condition (8) implies (9), since all derived permutations are $fg$ and the multiplicative group is infinite cyclic. Conversely, assume (9). By the derived presentation, the abelianization of $(G,+)$ is free abelian on the orbits of the derived permutations; this follows by abelianizing the relations $x+y=y+\theta_y(x)$. By indecomposability there is just one orbit, so $\ker\deg$ is the additive commutator subgroup of $G$. As $(G,+)$ is central-by-finite, Schur's theorem implies that this subgroup is finite. It is also a multiplicative subgroup because $\deg$ is a skew brace homomorphism. By torsion-freeness of $(G,\circ)$, it is zero, and hence $\deg$ is an isomorphism. This proves (7); the torsion implication is also a consequence of \cite[Theorem 6.2]{JKAV}.

Finally, (8) implies (11), since the derived permutations coincide with a single transitive permutation. By Proposition~\ref{prop:derived-lattice}, (10) implies (11): the atoms coincide with the derived orbits and there is only one orbit. Conversely, a unique atom of the derived subsolution lattice must be all of $X$, because every element belongs to an atom. This gives a two-element lattice, which is distributive, and the diagonal permutation $d$ acts transitively on $X$. Hence the derived solution is indecomposable, proving (10). Under (11), Proposition~\ref{prop:derived-lattice} gives $(G,+)\simeq\mathbb Z$, and the surjective degree map is an isomorphism, proving (7). Finally, the proof of that proposition shows that the atoms of the derived subsolution lattice are precisely the orbits of $d$. Thus (11) and (12) are equivalent.

The finite-section assertion follows from Proposition~\ref{prop:degree-obstruction}. If $(X,r)$ is injective, then the equality of all canonical generators under (6) forces $|X|=1$. This completes the proof.
\end{proof}

\begin{cor}
Let $(X,r)$ be a non-empty finite injective bijective non-degenerate solution with $|X|>1$, and put $G=G(X,r)$. There are a prime $p$ and a positive integer $n$ such that $G$ contains at least $p+1$ distinct sub-skew braces of index $n$. Moreover, a finite homomorphic image of $G$ has a non-distributive sub-skew brace lattice. In particular, these conclusions hold for every finite involutive non-degenerate solution with more than one element.
\end{cor}
\begin{proof}
By Theorem~\ref{thm:D}, there are $I\leq H\leq G$ with $I$ an ideal of finite index and $H/I$ the trivial skew brace on $C_p\times C_p$. Take the full preimages of the $p+1$ sub-skew braces of order $p$ of $H/I$ and set $n=p|G:H|$. The interval $[0,H/I]$ of $\mathcal L(G/I)$ is non-distributive.
\end{proof}

\begin{example}
For any positive integer $m$, take $X=\mathbb Z/m\mathbb Z$ and $r(x,y)=(y,x+1)$. This is a bijective non-degenerate permutation solution with $f=\operatorname{id}$ and $g:x\mapsto x+1$. The product $fg$ is transitive, so $G(X,r)$ is the trivial infinite cyclic skew brace by Theorem~\ref{thm:D}. For $m>1$ the solution is not injective. Thus arbitrarily large finite solutions can have the same structure skew brace, and the injectivity hypothesis in the preceding corollary cannot be omitted.
\end{example}

\begin{cor}\label{cor:derived-distributive}
Let $(X,r)$ be a non-empty finite bijective non-degenerate solution with indecomposable derived solution. Then the lattice of subsolutions of its derived solution is distributive if and only if the sub-skew brace lattice of $G(X,r)$ is distributive.
\end{cor}
\begin{proof}
This is the equivalence of (3) and (10) in Theorem~\ref{thm:D}.
\end{proof}

\begin{example}\label{ex:solution-lattice}
The original subsolution lattice cannot replace the derived subsolution lattice in the two-element criterion of Theorem~\ref{thm:D}. In fact, even the isomorphism type of the original subsolution lattice, together with the cardinality of the solution, does not determine distributivity of the sub-skew brace lattice of the structure skew brace.

Let $X=\mathbb Z/m\mathbb Z$ for $m>1$, and let $f$ be the permutation $x\mapsto x+1$. Consider the two permutation solutions
$$r_1(x,y)=(y,f(x)),\qquad r_2(x,y)=(f(y),f^{-1}(x)).$$
In both cases every non-empty subsolution is invariant under $f$, and hence is $X$. Thus both original subsolution lattices are two-element lattices. The derived permutations of $r_1$ all coincide with $f$, whereas those of $r_2$ are all the identity. By Theorem~\ref{thm:D}, $G(X,r_1)$ is the infinite cyclic trivial skew brace, while $G(X,r_2)$ has a non-distributive sub-skew brace lattice; in fact its additive group is free abelian of rank $m$ by Proposition~\ref{prop:derived-lattice}. In particular, distributivity of the derived subsolution lattice by itself is insufficient: both derived lattices are Boolean, but only the first has a unique atom.
\end{example}

\begin{example}\label{ex:independence-D}
The separate requirements in Theorem~\ref{thm:D}(8)--(10) cannot in general be omitted.

First take $X=\{a,b\}$ and the flip solution $r(x,y)=(y,x)$. This is a permutation solution with $f=g=\operatorname{id}$, but $fg$ is not transitive. Its structure skew brace is the trivial skew brace on $\mathbb Z^2$, since the defining relations are precisely commutativity and the lambda action is trivial. Thus $(G,\circ)$ is torsion-free and the derived subsolution lattice is Boolean, but the derived solution is decomposable. The lattice $\mathcal L(G)$ is not distributive: the subgroups $\langle a\rangle_+$, $\langle b\rangle_+$ and $\langle a+b\rangle_+$ have pairwise zero intersection and pairwise join $G$. This example shows that transitivity in (8) and indecomposability in (9) and (10) are indispensable. The assumption in (8) that $f$ and $g$ commute, however, is automatic for a solution of permutation form, by substitution into the Yang--Baxter equation.

For the converse independence, take $X=\{(12),(13),(23)\}\subseteq S_3$ and the rack solution $r(x,y)=(y,y^{-1}xy)$. This is its own derived solution, and the conjugations by the transpositions act transitively on $X$. It is not a permutation solution, since its right maps depend on $y$. Its derived subsolution lattice is the diamond $M_3$: the three singletons are subsolutions and any two distinct transpositions generate all of $X$ as a subrack. In particular, the lattice is not distributive.

The lambda action of the structure skew brace is trivial, because all the left maps are the identity. Its underlying group maps onto $S_3$ by sending each canonical generator to the corresponding transposition; the rack relations are respected by this map. Since the derived solution is indecomposable, its abelianization is infinite cyclic, by the derived presentation. Its commutator subgroup is finite, by central-by-finiteness and Schur's theorem, and is non-zero because the group maps onto the non-abelian group $S_3$. Thus $(G,\circ)$ has torsion. This example shows that the torsion-free hypothesis in (9) and distributivity in (10) are indispensable. It also shows that indecomposability alone cannot force a solution to be of permutation form.
\end{example}

\section*{Acknowledgements}
The authors are members of the association AGTA -- Advances in Group Theory and Applications. Maria Ferrara and Marco Trombetti acknowledge the support of GNSAGA (INdAM). Vicent P\'erez-Calabuig acknowledges support from grant PID2024-159495NB-I00, funded by MICIU/AEI/10.13039/501100011033 and ERDF/EU, and grant CIAICO/2023/007 of the Generalitat Valenciana. The author used OpenAI's ChatGPT for discussions on the subject and assistance with drafting and revising the manuscript. The mathematical assessment, the final exposition and responsibility for the content remain with the author. 
%


\begin{thebibliography}{99}
\bibitem{AlabdaliByott21} A. A. Alabdali and N. P. Byott, Skew braces of squarefree order, \emph{J. Algebra Appl.} \textbf{20} (2021), 2150128.
\bibitem{AP} A. Ballester-Bolinches, R. Esteban-Romero, M. Ferrara, V. P\'erez-Calabuig and M. Trombetti, The word problem and the conjugacy problem for the structure skew brace of a solution of the Yang--Baxter equation are solvable, \emph{Exp. Math.} (2026), 1--21, doi:10.1080/10586458.2025.2598349.
\bibitem{SS} A. Ballester-Bolinches, R. Esteban-Romero, M. Ferrara, V. P\'erez-Calabuig and M. Trombetti, Finite skew braces of square-free order and supersolubility, \emph{Forum Math. Sigma} \textbf{12} (2024), e39.
\bibitem{BPP} A. Ballester-Bolinches, P. P\'erez-Altarriba and V. P\'erez-Calabuig, On finite trifactorised groups and Sylow and Hall theorems for skew braces, \emph{Ricerche Mat.} (2026), doi:10.1007/s11587-026-01167-9.
\bibitem{Idealisation} S. Camp-Mora, J. P\'erez-Alemany and P. P\'erez-Altarriba, Idealisation of skew left braces, \emph{Mediterr. J. Math.} \textbf{23} (2026), Article 197, doi:10.1007/s00009-026-03191-3.
\bibitem{CDDFFT} A. Caranti, I. Del Corso, M. Di Matteo, M. Ferrara and M. Trombetti, On Dedekind skew braces, \emph{Results Math.} \textbf{81} (2026), Article 89.
\bibitem{Sylow} A. Caranti, I. Del Corso, M. Di Matteo, M. Ferrara and M. Trombetti, On the Sylow theorem for skew braces, \emph{Canad. Math. Bull.} (2026), doi:10.4153/S0008439526102392.
\bibitem{Damele} M. Damele, A Schur--Zassenhaus theorem for finite skew braces, arXiv:2606.29295 (2026).
\bibitem{FT} M. Ferrara and M. Trombetti, The Schur--Zassenhaus theorem and Sylow's third theorem for finite skew braces, arXiv:2606.30453 (2026).
\bibitem{GV} L. Guarnieri and L. Vendramin, Skew braces and the Yang--Baxter equation, \emph{Math. Comp.} \textbf{86} (2017), 2519--2534.
\bibitem{JKAV} E. Jespers, \L. Kubat, A. Van Antwerpen and L. Vendramin, Radical and weight of skew braces and their applications to structure groups of solutions of the Yang--Baxter equation, \emph{Adv. Math.} \textbf{385} (2021), 107767.
\bibitem{LV} V. Lebed and L. Vendramin, On structure groups of set-theoretic solutions to the Yang--Baxter equation, \emph{Proc. Edinburgh Math. Soc.} (2) \textbf{62} (2019), 683--717.
\bibitem{Ore} O. Ore, Structures and group theory. I, \emph{Duke Math. J.} \textbf{3} (1937), 149--174; II, \emph{Duke Math. J.} \textbf{4} (1938), 247--269.
\bibitem{Rump} W. Rump, Braces, radical rings, and the quantum Yang--Baxter equation, \emph{J. Algebra} \textbf{307} (2007), 153--170.
\bibitem{RumpCyclic} W. Rump, Classification of cyclic braces, \emph{J. Pure Appl. Algebra} \textbf{209} (2007), 671--685.
\bibitem{SK} A. Saki and D. Kiani, The lattice of subracks is atomic, \emph{J. Combin. Theory Ser. A} (2019), doi:10.1016/j.jcta.2018.09.010.
\bibitem{Truman} P. J. Truman, Analogues of Sylow's first theorem, Cauchy's theorem, and Hall's theorem for skew braces, arXiv:2606.18414 (2026), to appear in \emph{Bull. London Math. Soc.}
\end{thebibliography}
\end{document}